\documentclass[11pt]{article}
\usepackage[T1]{fontenc}
\usepackage{lmodern,amsmath,amssymb,amsthm,booktabs,mathtools}
\usepackage[margin=26mm]{geometry}
\usepackage[hidelinks]{hyperref}
\usepackage{microtype}
\hypersetup{pdftitle={The free word problem for orthomodular lattices is undecidable},
pdfauthor={Joaquim Reizi Higuchi}}
\newtheorem{theorem}{Theorem}[section]
\newtheorem{lemma}[theorem]{Lemma}
\newtheorem{proposition}[theorem]{Proposition}
\newtheorem{corollary}[theorem]{Corollary}
\theoremstyle{definition}
\newtheorem{definition}[theorem]{Definition}
\newcommand{\eps}{\varepsilon}
\newcommand{\markend}{\mathord{\#}}
\newcommand{\es}{\mathcal E}
\newcommand{\Eq}{\operatorname{Eq}}
\newcommand{\fin}{\mathrm{fin}}
\newcommand{\ol}{\mathsf{OML}}
\newcommand{\Sym}{\operatorname{Sym}}
\newcommand{\proj}{\operatorname{Pr}}

\newcommand{\lab}{\mathbf o}

\newcommand{\NN}{\mathbb N}
\newcommand{\ZZ}{\mathbb Z}
\newcommand{\D}{\mathcal D}

\newcommand{\abs}[1]{\lvert#1\rvert}
\newcommand{\dom}{\mathcal A}
\newcommand{\Pairs}{\mathcal T}

\newcommand{\X}{\mathsf X}
\newcommand{\Y}{\mathsf Y}
\newcommand{\U}{\mathsf U}
\newcommand{\V}{\mathsf V}
\newcommand{\A}{\mathsf A}
\newcommand{\B}{\mathsf B}
\newcommand{\altA}{\overline{\mathsf A}}
\newcommand{\altB}{\overline{\mathsf B}}
\newcommand{\mm}{\mathsf m}
\newcommand{\pin}{\mathsf z}
\newcommand{\sh}[2]{\left[\,#1\ \middle|\ #2\,\right]}

\title{The free word problem for orthomodular\\lattices is undecidable}
\author{Joaquim Reizi Higuchi\\[-1pt]\small\href{https://orcid.org/0009-0006-1392-3770}{ORCID 0009-0006-1392-3770}\\[-1pt]\small\texttt{joaquim-reizi@alumni.tus.ac.jp}}
\date{Preprint, version 1.1 \quad 13 December 2026}
\begin{document}
\maketitle
\begin{abstract}
The free word problem for orthomodular lattices is undecidable
even for identities without premises on a fixed alphabet of sixty
variables. This answers Problem~3 of Harding and Wang. For each
proposed decision machine we construct an equation on which a
negative answer implies validity in every orthomodular lattice,
whereas a positive answer yields a finite counterexample of height
exactly four. The diagonal argument uses no group undecidability
theorem. Its main ingredient is a translation of group words into
equations. The same equation tests triviality in the presented
group and in all its finite quotients when interpreted in all
lattices of the variety and in its finite members, respectively.
A single computer-assisted graph calculation on 49,063 vertices
suffices for both interpretations. The translation and the direct
diagonal argument are formalized in Lean.
\end{abstract}

\section{The decision problem}\label{sec:intro}

An orthomodular lattice (OML) is a bounded lattice equipped
with an order reversing involution $x\mapsto x'$ such that
$x\wedge x'=0$, $x\vee x'=1$, and
\[
             x\le y\ \Longrightarrow\ x\vee(y\wedge x')=y .
\]
Write $x\perp y$ for $x\le y'$. We use the language
$\wedge,\vee,{}',0,1$. The constant $1$ can be written as $0'$,
and $0$ as $x\wedge x'$. An identity is a pair of terms, tested
for equality under \emph{every} assignment. For a class
$\mathcal K$ let $\Eq(\mathcal K)$ denote its valid identities.
Write $\ol$ for all OMLs and $\ol_{\fin}$ for the finite ones.

Harding and Wang \cite[Problem~3]{HW} ask whether the free
word problem for $\ol$ is solvable. An equality of terms in the
free algebra on their variables is equivalent to validity in
$\ol$. The question therefore concerns a single algorithm for
$\Eq(\ol)$. There are no defining relations on the inputs.

Write $N_4$ for the set of identities
with a counterexample in a \emph{finite} OML of height
exactly four. Height counts strict steps in a chain.

\begin{theorem}[Inseparability]\label{thm:sep}
Even on the fixed alphabet of sixty variables, no algorithm
halts on every pair of terms, accepts all of $\Eq(\ol)$
and rejects all of $N_4$.
\end{theorem}

In particular $\Eq(\mathcal K)$ is undecidable whenever
$\mathcal K$ contains all the finite OMLs of height exactly
four and consists of OMLs. The two sets in
Theorem~\ref{thm:sep} are disjoint and computably enumerable,
one by equational proofs and the other by finite tables.
For the former, replace the conditional orthomodular law
by $x\vee((x\vee y)\wedge x')=x\vee y$ and enumerate
equational derivations. The term algebra modulo derivable
equality satisfies the axioms and separates any pair for
which no derivation exists. For the latter, enumerate the
finite operation tables, test all the axioms and chain
lengths, and try every assignment to the sixty variables.
A procedure allowed to diverge outside their union could simply
interleave these two searches. Totality on all pairs matters.

Section~\ref{sec:diagonal} proves the theorem by constructing
a single test equation for any proposed machine. It uses
Theorem~\ref{thm:main} but no group
undecidability theorem. In this proof the presentation
can depend on the machine. The proof is included in the Lean
formalization, down to deterministic one-tape Turing machines.

\paragraph{Scope.}
The input consists of two arbitrary finite term trees over a
fixed list of variables. The separate $W_5$ tests for Sasaki
words play no role here. We impose no
Hilbert-space representation. In particular, the argument does
not decide the equational theory of $\mathcal C(H)$ or
characterize embeddability in such lattices
\cite[Problems~6 and~7]{HW}.

Two related constructions illustrate the difficulty. A height
bound of four permits a reduction in which the bound is used
in the validity proof \cite{PH}. A fixed compatibility premise
can instead be used to control projections \cite{PC}. To remove
both restrictions we give each intermediate stage its own
upper bound and construct them all from projections of a
single element. No assumption on the values assigned to the
variables will be made in the proof of validity.

\paragraph{The translation used in the proof.}
Use an alphabet $\dom=\{1,\ldots,m\}$ and a finite list $R$
of pairs of words. We require for each letter $a$ some $b$
with $(ab,\eps),(ba,\eps)\in R$, where $\eps$ is the empty
word. We call this a presentation with inverse letters.
Write $u\equiv_R v$ if one can pass from $u$ to $v$ by
replacing one side of a pair by the other in arbitrary contexts,
in finitely many steps. This is the congruence generated by $R$.
The monoid $G_R=\dom^*/{\equiv_R}$ is a group. Any finite presentation of a group, finite or infinite,
can be put in this form by adjoining separate symbols for
inverses. A relator is paired with $\eps$. By the universal
property the resulting group is the original one. Let
\[
 \begin{aligned}
 W_R&=\{w:w\equiv_R\eps\},\\
 W_R^{\fin}&=\{w:w\text{ maps to the identity in every finite
 quotient of }G_R\}.
 \end{aligned}
\]
One may test the second condition on all assignments of letters
to permutations of a finite set satisfying $R$. The image of such
an assignment is a finite quotient, and each finite quotient acts
faithfully by left translations.

\begin{theorem}[Simultaneous reduction]\label{thm:main}
There is an effective construction of a single identity
$\es_R(w)$ on at most $60$ variables such that
\begin{align}
 \es_R(w)\in\Eq(\ol)&\iff w\in W_R, \label{eq:main}\\
 \es_R(w)\in\Eq(\ol_{\fin})&\iff w\in W_R^{\fin}.\label{eq:fin}
\end{align}
For fixed $R$ and alphabet, the ordinary prefix string of the
identity is $u f(w)v$, with fixed strings $u,v$ and a fixed
monoid morphism $f$. In particular its length is linear in
$\abs w+1$.
\end{theorem}

Moreover, failure of validity on the left of \eqref{eq:main} or \eqref{eq:fin}
can be witnessed in height exactly four, with a finite witness
in the second case. Only the forward construction on trivial
words and the construction from a detecting finite quotient
will be needed for the diagonal argument.

\paragraph{Plan of proof.}
For a machine $D$ we shall construct a presentation $R_D$ and
a word $z_D$. The machine sees only the prefix string of
$\es_{R_D}(z_D)$. The two possible halting computations will give
\[
 \begin{array}{ccl}
 D\text{ says no}&\Longrightarrow z_D\in W_{R_D}
     &\Longrightarrow \es_{R_D}(z_D)\in\Eq(\ol),\\
 D\text{ says yes}&\Longrightarrow z_D\notin W_{R_D}^{\fin}
     &\Longrightarrow \es_{R_D}(z_D)\in N_4 .
 \end{array}
\]
The construction depends on the machine table alone. Neither
run needs to be found in order to write the equation.

A rewriting path produces a word in a monoid of pairs.
A finite list of lower inequalities and a finite list of upper
inequalities then imply the desired identity. In
Sections~\ref{sec:projection} and~\ref{sec:terms} we make
both lists hold identically. For the reverse direction the
values must still retain enough information to detect a
nontrivial group element. Section~\ref{sec:binary} reduces
the required operations to two permutations.
Sections~\ref{sec:rect}--\ref{sec:geometry} realize them
by projections. Section~\ref{sec:finish} gives the two
equivalences, including the extraction of a finite quotient
from an arbitrary finite counterexample. The finite table
used in the realization is specified in Appendix~\ref{sec:table}.

\section{Two actions on a partially ordered set}\label{sec:pairs}

Put $B=\dom\cup\{\markend\}$ with a new symbol $\markend$.
We use a paired rewriting argument as in \cite{PC}. The following
pairs of words over $B$ will be called tiles.
\[
 \Pairs=\{(\eps,\markend)\}\ \cup\
 \{(a,a):a\in B\}\ \cup\
 \{(u,v),(v,u):(u,v)\in R\}.
\]
Let $M$ be the submonoid of $B^*\times B^*$ generated by
$\Pairs$. Multiplication concatenates on each side separately.

\begin{lemma}\label{lem:bridge}
If $w\equiv_R\eps$, there is a pair $(s,t)\in M$
such that $w\markend s=t$ as strings.
\end{lemma}
\begin{proof}
After a path from $w$ to $v$ we can arrange
$w\markend s=t\markend v$. For the initial path take
$(s,t)=(w,w)$. For a step from $v$ to $v_1$ the pair
$(v_1,v)$ belongs to $M$ by copying the two contexts and
using a rule tile. Multiply the current pair on the right
by $(\markend,\markend)(v_1,v)$. We obtain
\[
 w\markend s\markend v_1
       =t\markend v\markend v_1 .
\]
At $v=\eps$ multiply by $(\eps,\markend)$.
\end{proof}

For each $a\in B$ let $L_a,R_a$ be order preserving self-maps
of a partially ordered set. Assume $L_aR_b=R_bL_a$ for all
$a,b$, where products are compositions with the rightmost
map applied first. Extend the two families to words by
multiplication, using the identity map for $\eps$. Then
$T_{u,v}=L_uR_v$ is a monoid action of $B^*\times B^*$.

\begin{lemma}\label{lem:order}
Suppose $Y\le X$ and
\[
  Y\le T_{u,v}Y\quad((u,v)\in\Pairs),\qquad
  T_{a,a}X\le X\quad(a\in B).
\]
If $w\equiv_R\eps$, then $L_{w\markend}Y\le X$.
\end{lemma}
\begin{proof}
Monotonicity extends the first family to $M$ and the second
to every diagonal pair $(t,t)$. Apply Lemma~\ref{lem:bridge} to get
\[
 L_{w\markend}Y
 \ \le\ L_{w\markend}T_{s,t}Y
 \ =\ T_{t,t}Y
 \ \le\ T_{t,t}X
 \ \le\ X . \qedhere
\]
\end{proof}

There is no commutation assumption within either family.
In the examples the marked point $Y$ represents the group
identity. The left family multiplies by group elements on
the left and the right family by inverses on the right.

\section{Projection identities}\label{sec:projection}

We collect the lattice facts needed to apply
Lemma~\ref{lem:order}. Everything in this section holds in
an arbitrary OML. The Sasaki projection and its right adjoint are
\[
 P_p x=p\wedge(p'\vee x),\qquad G_p x=p'\vee(p\wedge x).
\]
Orthomodularity gives
$p'\vee P_p x=p'\vee x$, and its dual gives $P_p x=x$
when $x\le p$. Consequently
\[
 P_p x\le y\iff x\le G_p y,\qquad
 P_p x\perp y\iff x\perp P_p y.
\]
Indeed the forward implication of the first equivalence follows
by joining $p'$ to both sides of $P_p x\le p\wedge y$.
Conversely apply $P_p$ to $x\le G_p y$.
The second equivalence follows from $G_p(y')=(P_p y)'$.
In particular $P_p$ preserves finite joins. For $r\le p$,
\begin{equation}\label{eq:absorb}
              P_r P_p x=P_r x,
\end{equation}
by joining $r'$ to $p'\vee P_p x=p'\vee x$.

Say that $x$ splits over $p$ if
$x=(p\wedge x)\vee(p'\wedge x)$.
If $u\le p$ and $v\le p'$, then
$p\wedge(u\vee v)=u$, by bounding $u\vee v$ by $u\vee p'$.
The analogous equality holds for $p'$. Thus the elements
splitting over $p$ have coordinatewise joins in the two
intervals below $p$ and $p'$. Their complements are coordinatewise
relative complements. Indeed
$(p\wedge u')\vee(p'\wedge v')$ is orthogonal to $u\vee v$
and their join is $1$. An orthogonal complement with this
property is unique by the dual orthomodular law. This proves
the same assertion about meets by duality. We will use this
two-coordinate calculation only on elements for which the
indicated splitting holds.

If $q$ splits over $p$, then $P_p q=p\wedge q$ and
\begin{equation}\label{eq:comm}
             P_p P_q x=P_{p\wedge q}x .
\end{equation}
In fact $P_p P_q x\le P_p q\le q$, so the result lies below
$p\wedge q$. As a result,
\[
 P_pP_qx=P_{p\wedge q}P_pP_qx
         =P_{p\wedge q}P_qx=P_{p\wedge q}x
\]
by two applications of \eqref{eq:absorb}.
Splitting is symmetric. To see this, put $u=p\wedge q$,
$v=p'\wedge q$. The formula for $q'$ just proved gives
$p\wedge q'=p\wedge u'$, so $p=u\vee(p\wedge q')$.

\begin{lemma}\label{lem:shortcut}
For $h=P_p x$ and $k=P_{p'}x$ one has
\[
      h\vee k=x\vee k=x\vee h .
\]
In particular $k\perp r$ implies $P_r P_p x=P_r x$.
\end{lemma}
\begin{proof}
We have $x\le p\vee k$. Put $t=(x\vee k)\wedge k'$.
Since $p\le k'$, we have $t\le(p\vee k)\wedge k'=p$.
Orthomodularity gives $x\vee k=t\vee k$. As $k\le p'$,
applying $P_p$ to both sides gives $h=t$. Interchange $p,p'$
for the other equality. Apply $P_r$ to $h\vee k=x\vee k$
and use $P_r k=0$.
\end{proof}

We use the following unary term with parameters $a,d$.
\[
 F^d_a(x)=(a'\vee d)\wedge((a\vee d)\vee x),\qquad
 C^d_a=F^d_a(0).
\]
In particular $F^0_a=P_{a'}$ and $C^0_a=0$.

\begin{lemma}\label{lem:normal}
Suppose $a\le l$, $b\le l'$ and $d$ splits over $l$.
Then
\[
 F^d_a F^d_b(x)
    = C^d_a\vee C^d_b\vee P_{(a\vee b\vee d)'}x
    = F^d_b F^d_a(x).
\]
\end{lemma}
\begin{proof}
Put $D=a\vee d$, $E=b\vee d$.
Since $D'\le a'\vee d$, orthomodularity gives
$a'\vee d=D'\vee C^d_a$.
Also $D\vee x=D\vee P_{D'}x$. Taking the meet by the
two-coordinate calculation over $D$ gives
\begin{equation}\label{eq:oneF}
           F^d_a(x)=C^d_a\vee P_{D'}x .
\end{equation}
The analogous formula holds for $b,E$.

Write $D=d\vee r$, $E=d\vee s$, where
$r=D\wedge d'$, $s=E\wedge d'$. By the two-coordinate
calculation over $l$, $r\le l$ and $s\le l'$. Indeed $D$
and $d$ have the same second coordinate and $E$ and $d$
the same first coordinate. Thus $d,r,s$ are mutually
orthogonal, so $E=d\vee s$ splits over $D$, and $E'$ splits
over $D'$ as well. The inequalities $d\le C^d_b\le E$ give
$C^d_b=d\vee(C^d_b\wedge d')$ with $C^d_b\wedge d'\le s\le D'$.
Since $C^d_a\ge d$,
\[
 C^d_a\vee P_{D'}C^d_b=C^d_a\vee C^d_b .
\]
Substitute the formula for $F^d_b$ in \eqref{eq:oneF} and
use \eqref{eq:comm} on $D',E'$. The result is symmetric.
\end{proof}

For a list of elements $\mathbf a$ let $F^d_{\mathbf a}$ be
the product of the corresponding unary maps in list order.

\begin{lemma}\label{lem:repair}
Let $\delta(y,t)=y\wedge(y\wedge t)'$.
For any list $\mathbf a$, if
$\delta(y,F^0_{\mathbf a}y)\le d$, then
\[
                y\vee d\le F^d_{\mathbf a}(y\vee d).
\]
\end{lemma}
\begin{proof}
Each factor is monotone in its argument, dominates the
corresponding factor at $d=0$, and has value at least $d$.
Thus $F^d_{\mathbf a}(y\vee d)$ dominates both
$t=F^0_{\mathbf a}y$ and $d$, including for the empty list.
Use $y=(y\wedge t)\vee\delta(y,t)$.
\end{proof}

\section{A term with no hypotheses on the assignment}\label{sec:terms}

Let $I$ be a finite set with a distinguished member $0$,
called the root. For each $t\in B$ choose a nonempty list
$\pi_t$ of members of $I$ starting and ending at $0$.
A transition is a consecutive pair in $(0)\pi_t$, so there
is an initial transition $0\to0$ even when $\pi_t=(0)$.
Use every occurrence in the lists. We specify the lists in
Section~\ref{sec:binary}. The construction here works for
any such choice.

The variables are $l,y,z$ and
$\widehat a_i,\widehat b_i,\widehat H_i$ for $i\in I$.
Set $a_i=\widehat a_i\wedge l$,
$b_i=\widehat b_i\wedge l'$. For the moment let $d$ be
any element. Read a list by replacing its entries by $a_i$
on the left and by $b_i$ on the right. In formulas, for
$\pi_t=(i_1,\ldots,i_k)$ put
\[
  L_t^d=F^d_{a_{i_1}}\cdots F^d_{a_{i_k}},\qquad
  R_t^d=F^d_{b_{i_1}}\cdots F^d_{b_{i_k}},\qquad
  T_{u,v}^d=L_u^d R_v^d ,
\]
extending both actions to words as before.

\subsection{Lower bounds}

Define the following terms in order.
\begin{align*}
 e&=\bigvee_{(u,v)\in\Pairs}\delta(y,T^0_{u,v}y),\\
 d&=P_l e\vee P_{l'}e,\qquad Y=y\vee d .
\end{align*}
There is no recursion since $e$ uses superscript $0$.
Lemma~\ref{lem:shortcut} gives $e\le d$, and $d$ splits over
$l$. Lemma~\ref{lem:normal} now gives all the commutations
$L_t^d R_s^d=R_s^d L_t^d$. Applying Lemma~\ref{lem:repair}
to the concatenation of the two lists for a tile gives
\begin{equation}\label{eq:lower}
                 Y\le T^d_{u,v}Y\qquad ((u,v)\in\Pairs).
\end{equation}

\subsection{Upper bounds}

Put
\[
 p_i=(a_i\vee b_i\vee d)',\quad
 C_i=C^d_{a_i}\vee C^d_{b_i},\quad H_i=\widehat H_i\wedge p_i .
\]
For each transition $i\to j$ use the term
\[
  D_{ij}= G_{H_i}(C_j')\wedge G_{H_i}(G_{p_j}H_j)
                       \wedge G_{H_i'}(H_j').
\]
The common element and the upper bounds are
\begin{equation}\label{eq:anchor}
 \beta=z\wedge G_{H_0}(Y')\wedge\bigwedge_{i\to j} D_{ij},
 \qquad Z_i=P_{H_i}\beta,\qquad X_i=Z_i'.
\end{equation}
We call $z$ the anchor. To understand the three factors,
consider what is needed to move an upper bound one step
backwards. The first factor controls the constant term in
Lemma~\ref{lem:normal}. The next two allow the projection
part to be treated by moving $Z_i$ forwards instead. Using
one and the same $\beta$ at both ends is essential.

\begin{lemma}\label{lem:upper}
Under every assignment, $Y\le X_0$ and
$F^d_{a_j} F^d_{b_j} X_j\le X_i$ for each transition $i\to j$.
Thus $T^d_{t,t}X_0\le X_0$ for every $t\in B$.
\end{lemma}
\begin{proof}
By adjunction $Z_0\le Y'$. The three factors in $D_{ij}$
give respectively
\[
 Z_i\le C_j',\qquad P_{p_j}Z_i\le H_j,\qquad
                   P_{H_i'}\beta\perp H_j .
\]
We claim that $P_{p_j}Z_i=Z_j$. Indeed
\[
 P_{p_j}Z_i
   =P_{H_j}P_{p_j}Z_i
   =P_{H_j}Z_i
   =P_{H_j}\beta
   =Z_j .
\]
Here the second equality uses $H_j\le p_j$ and
\eqref{eq:absorb}, and the third uses
Lemma~\ref{lem:shortcut} with the last orthogonality above.
It follows that $P_{p_j}X_j\perp Z_i$, since
$P_{p_j}Z_i\perp X_j$. We also have $C_j\le X_i$.
Lemma~\ref{lem:normal} proves the desired bound.
For a whole list commute left factors past right factors
to form one pair per position. Starting at the last position
with $X_0$ and using monotonicity gives the bound at the
preceding root.
\end{proof}

\subsection{The identity}

We take
\begin{equation}\label{eq:identity}
 \boxed{\quad \es_R(w)\ :\qquad
    X_0\vee L^d_{w\markend}Y=X_0 .\quad}
\end{equation}
All symbols except the original variables stand for terms.
The inequalities in \eqref{eq:lower} and Lemma~\ref{lem:upper}
hold automatically. By Lemma~\ref{lem:order},
\begin{equation}\label{eq:forward}
     w\in W_R\quad\Longrightarrow\quad
                     \es_R(w)\in\Eq(\ol).
\end{equation}

For precision one may use the following exact syntax. The
tile list starts with $(\eps,\markend)$, then copies in the
order $\markend,1,\ldots,m$, then both orientations of each
rule in order. The join for $e$ folds to the right ending in
$0$. In each $D_{ij}$ take the first two factors together.
Meet the list starting with $G_{H_0}(Y')$ and followed by the
$D_{ij}$ in letter and transition order, folding to the right
ending in $z$. Thus the factors of \eqref{eq:anchor} are
ordered with $z$ last. Visit $\markend,1,\ldots,m$ in this
order and retain every transition, including repetitions.
In $p_i$ join $a_i,b_i$ first. Use prefix notation
with one token per operation, variable, constant and equality,
and read the left side of the equality first.
For a fixed presentation, $X_0,d,Y$ and the lists are fixed.
The final argument of $F^d_a$ occurs once, at the end of its
prefix string. Hence each $L^d_t$ contributes a fixed initial
string in front of that argument. This proves the assertion
about $uf(w)v$ in Theorem~\ref{thm:main}. The list for every
letter contains at least one factor.

\paragraph{When the bounds preserve a counterexample.}
Suppose in an OML we have chosen $l,y,z$, axes $a_i\le l$,
$b_i\le l'$, and elements $M_i\le(a_i\vee b_i)'$ satisfying
\begin{align}
 &y\perp M_0,\qquad T^0_{u,v}y=y\quad ((u,v)\in\Pairs),
                                                        \label{eq:raw1}\\
 &P_{M_i}z=M_i\quad(i\in I),                             \label{eq:raw2}\\
 &P_{(a_j\vee b_j)'} M_i=M_j,\qquad
        z\perp P_{M_i'}M_j\quad(i\to j).                \label{eq:raw3}
\end{align}
Assign $\widehat a_i=a_i,\widehat b_i=b_i,\widehat H_i=M_i$.
Then $e=d=0$, $Y=y$, $C_i=0$ and $H_i=M_i$.
The element $z$ lies below every factor used in the meet for
$\beta$. For the last factor of $D_{ij}$ use
$P_{M_i'}z\perp M_j$, equivalent to the last part of
\eqref{eq:raw3}. The other factors follow by adjunction.
Thus $\beta=z$, $Z_i=M_i$, and \eqref{eq:identity} fails
precisely when
\begin{equation}\label{eq:rawtest}
                    L^0_{w\markend} y\not\perp M_0 .
\end{equation}

\section{Reading a presentation with two cycles}\label{sec:binary}

We first encode finitely many permutations by words in two
permutations. This keeps the number of variables independent
of the presentation. Permutations too are multiplied by
composition, with the rightmost applied first.

\begin{lemma}\label{lem:binary}
There are binary words $c_1,\ldots,c_m$, computable from
$m$, with the following property. Given permutations $g_i$
of any set $S$, there are a set $\Omega$, finite if $S$ is
finite, and permutations $s_0,s_1$ of $\Omega$ such that
for any words $u,v$ over $\dom$,
\[
        g_u=g_v\iff s_{c(u)}=s_{c(v)} .
\]
Here $c$ is extended by concatenation, and word subscripts
denote products.
\end{lemma}
\begin{proof}
For a permutation $g$ of $S$ choose an involutory permutation
$j$ with $jg=g^{-1}j$. On each orbit choose a base point $x$
and send $g^r x$ to $g^{-r}x$, for $r\in\ZZ$. This is
well defined for both finite and infinite orbits. On
$S\times\{0,1\}$ put
\[
 P(x,0)=(gjx,0),\quad P(x,1)=(jx,1),\qquad
 Q(x,b)=(jx,1-b).
\]
Then $P^2=Q^2=1$ and $(PQ)^2(x,b)=(gx,b)$.
Choose such $P_i,Q_i$ for each $g_i$.

Put $h=2m+2$, $N=2mh+1$, and use $N$ blocks, indexed by
$\ZZ/N\ZZ$, each a copy of $S\times\{0,1\}$. Let $s_0$
advance the block index by one, preserving the data.
Let $s_1$ preserve blocks and act by $P_i$ on block $i$
and by $Q_i$ on block $ih$ for $1\le i\le m$, with the
identity elsewhere. The binary words are
\begin{equation}\label{eq:code}
 d_a=0^{N-a}\,1\,0^a,\qquad
               c_i=d_i d_{ih} d_i d_{ih}.
\end{equation}
Thus $s_{d_a}$ on block $k$ applies the local action of
$s_1$ on block $k+a$. For both $k+i$ and $k+ih$ to lie
in the designated positions, one needs $k=0$. Indeed an
ordered difference equal to $ih-i$ modulo $N$ must equal it
over the integers since both differences have magnitude at
most $mh$. This difference exceeds $m$ and is not divisible
by $h$. The two positions must therefore be $j$ and $lh$,
in this order. Reduction modulo $h$ gives $j=i$ and hence
$l=i$. On each other block the product of the two local
actions squares to the identity. On block $0$ its square
applies $g_i$ on the data coordinate. Thus arbitrary products
have exactly the claimed equality test.
\end{proof}

Take $I=\{0,\ldots,18\}$, with two directed cycles
\[
  0\to1\to\cdots\to9\to0,\qquad
  0\to10\to\cdots\to18\to0.
\]
Write $i_{b,k}$ for the vertex in position $k$ of cycle
$b=0,1$, with $i_{b,0}=i_{b,10}=0$. Its list of length ten
is $\lambda_b=(i_{b,0},\ldots,i_{b,9})$.
For letter $a$, replace successive bits of $c_a$ by their
lists and append one final $0$ to give $\pi_a$.
Take $\pi_{\markend}=(0)$. All transitions are cycle edges
or $0\to0$. There are $3+3\abs I=60$ variables.

\begin{proposition}[Realization needed]\label{prop:frame}
For any $s_0,s_1\in\Sym(\Omega)$ there is an OML of height
exactly four, finite if $\Omega$ is finite, with
$a_i\le l$, $b_i\le l'$, $M_i\le(a_i\vee b_i)'$ and elements
$l,z,M_i$ as in \eqref{eq:raw2}--\eqref{eq:raw3}, and
points $y_g$ indexed by $g\in\Sym(\Omega)$ satisfying
\begin{align}
  y_g\perp M_0&\iff g=1,                                  \label{eq:detect}\\
  P_{a_0'}y_g&=P_{b_0'}y_g=y_g,                           \label{eq:root}\\
  F^0_{a(\lambda_b)}y_g&=y_{s_b g},\qquad
  F^0_{b(\lambda_b)}y_g=y_{g s_b^{-1}} .                 \label{eq:laps}
\end{align}
Here $a(\lambda_b)$ denotes the list of left axes on the
indicated cycle and $b(\lambda_b)$ the list of right axes.
\end{proposition}

Assuming this proposition, let $g_i$ satisfy the relations $R$
with $g_w\ne1$. Apply Lemma~\ref{lem:binary} and take $y=y_1$.
For words $u,v$ without $\markend$,
\[
               T^0_{u,v}y_1=y_{s_{c(u)}s_{c(v)}^{-1}} .
\]
For example, a right product with subscripts $b_1 b_2$ acts by
right multiplication by $s_{b_2}^{-1}s_{b_1}^{-1}$.
The symbol $\markend$ fixes all these points on both sides.
Every tile thus fixes $y_1$, proving \eqref{eq:raw1}.
Also $L^0_{w\markend}y_1=y_{s_{c(w)}}$ is not orthogonal
to $M_0$. By \eqref{eq:rawtest} this gives a counterexample.
We next prove the proposition.

\section{Orthogonality graphs}\label{sec:rect}

Let $E$ be a symmetric irreflexive relation on a nonempty set
of vertices. Write $a\sim b$ for $E(a,b)$, $N(a)$ for the
neighbors of $a$, and $S^*=\bigcap_{a\in S}N(a)$.
A set is closed if $S=S^{**}$. A rectangle $(a,b;c,d)$
means that $a\ne b$, $c\ne d$, and each of $a,b$ is adjacent
to both $c,d$. No other adjacencies are prescribed.

\begin{definition}\label{def:rect}
The rectangle conditions are as follows.
\begin{enumerate}
\item Every vertex has a neighbor. For each adjacent pair $a,b$
there exist $c,d$ forming a rectangle $(a,b;c,d)$.
\item For every rectangle $(a,b;c,d)$, all members of
$N(c)\cap N(d)$ are adjacent to all members of $N(a)\cap N(b)$.
\item For every rectangle $(a,b;c,d)$, the vertex $c$ has
exactly one neighbor in $N(a)\cap N(b)$.
\end{enumerate}
Write $\proj(a,b;t)$ if $a,b$ are the first side of a rectangle,
$a\sim t$, and $N(a)\cap N(b)\subseteq N(t)$.
\end{definition}

\begin{lemma}\label{lem:polar}
Under these conditions the closed sets form a complete
atomistic OML of height four. The atoms are singletons,
which we identify with vertices. One has
\[
 \proj(a,b;t)\ \Longrightarrow\ P_{a'}b=t,\qquad
        a\not\sim b\ \Longrightarrow\ P_a b=a .
\]
\end{lemma}
\begin{proof}
The operation $*$ reverses inclusions, $S\subseteq S^{**}$
by symmetry and $S^{***}=S^*$. Thus the closed sets form
a complete lattice under inclusion, with intersection for
meet, closure of union for join and $*$ for orthocomplement.
Irreflexivity gives $S\cap S^*=\varnothing$. With $V$ the
vertex set, $V^*=\varnothing$ and $\varnothing^*=V$.
Thus the bottom and top are exactly $\varnothing,V$,
and $(S\cup S^*)^*=S^*\cap S=\varnothing$ for closed $S$,
so $S\vee S^*=V$. The double polar fixes each closed set,
giving the required involution even for infinite $V$.

To prove that singletons are closed, suppose
$N(a)\subseteq N(x)$. Choose $b\sim a$ and a rectangle
$(a,b;c,d)$. Now $a,x$ are both neighbors of $b$ in
$N(c)\cap N(d)$. Uniqueness gives $x=a$. Since every closed
set is the join of its points, this also identifies all atoms.

We show that if $A,B$ are closed, $A\subseteq B^*$ and
$A^*\cap B^*=\varnothing$, then $A=B^*$.
If one is empty the conclusion follows by closure.
If each has at least two points, choose distinct $a,b\in A$
and distinct $c,d\in B$. The second rectangle condition
makes every $x\in B^*$ adjacent to every $y\in A^*$, so
$x\in A$. Suppose $A$ has at least two points $a,b$
and $B=\{c\}$. If some $d\in A^*$ differs from $c$, use
$(a,b;c,d)$. The neighbor of $c$ in $N(a)\cap N(b)$
is adjacent to all of $A$ by the second condition, since
$A\subseteq N(c)\cap N(d)$. It belongs to $A^*\cap B^*$,
a contradiction. Thus $A^*=B$. Interchanging $A,B$ gives
the other singleton case. If both are singletons their
adjacency gives a common neighbor, also a contradiction.

For closed $A\subseteq B$ set $J=A\vee(B\cap A^*)$.
Then $J\subseteq B$. A point of $J^*\cap B$ would be in
$B\cap A^*\subseteq J$, which is impossible. The preceding
argument applied to $J,B^*$ proves $J=B$, as required.

If $A\subseteq B$ with $\abs A,\abs{B^*}\ge2$, take the two
sides of a rectangle in $A,B^*$. The second condition gives
$B\subseteq A^{**}=A$. In a chain of five strict steps the
two middle sets would satisfy these size bounds by counting
two strict steps below and, on taking polars, two above.
For the lower bound choose adjacent $a,b$ and a rectangle
$(a,b;c,d)$. Then
\[
       0<a<a\vee b<c'<1.
\]
The middle join is below $d'$ also, so equality with $c'$
would imply $d\le c$, contrary to distinctness of the atoms.

Finally $P_{a'}b=a'\wedge(a\vee b)$ consists of points
adjacent to $a$ and to every member of $N(a)\cap N(b)$.
If $\proj(a,b;t)$ it contains $t$. Every point in it must
be the unique neighbor of $a$ in $N(c)\cap N(d)$ for
any rectangle $(a,b;c,d)$. For $a\not\sim b$, $P_a b$
is below the atom $a$, and it cannot be zero, since that
would give $b\le a'$ by adjunction.
\end{proof}

\paragraph{What we must realize in a graph.}
For each $i\in I$ we will use vertices $\A_i,\B_i,\mm_i$,
and a single vertex $\pin$. For $g\in\Sym(\Omega)$ we will
also use $h_i(g),v_i(g)$ with $h_0(g)=v_0(g)=y_g$.
We need the following adjacencies.
\begin{align}
 &\A_i\sim\B_j\quad(i,j\in I),\qquad
 \mm_i\sim\A_i,\quad\mm_i\sim\B_i,\quad
                    \mm_i\not\sim\pin,                   \label{eq:axis}\\
 &y_g\sim\A_0,\qquad y_g\sim\B_0,\qquad
                    y_g\sim\mm_0\iff g=1.                \label{eq:base}
\end{align}
For a cycle edge $i=i_{b,k}\to j=i_{b,k+1}$ we need vertices
$t,q$ with
\begin{align}
   &\proj(\mm_i,\mm_j;t),\quad \pin\sim t,\quad
     \proj(\B_j,\mm_i;q),\quad \proj(\A_j,q;\mm_j),
                                                        \label{eq:turn}\\
   &\proj(\A_i,h_j(g);h_i(\sigma g)),\qquad
    \proj(\B_i,v_j(g);v_i(g\sigma^{-1})),                \label{eq:walk}
\end{align}
where $\sigma=s_b$ for $k=0$ and $\sigma=1$ otherwise.
The vertices in these formulas need not all be distinct.

Indeed, take $a_i=\A_i$, $b_i=\B_i$, $M_i=\mm_i$,
$z=\pin$ as atoms and $l=\bigvee_i a_i$.
Then \eqref{eq:axis} places all axes on the required sides,
puts $M_i$ below $(a_i\vee b_i)'$, and gives
\eqref{eq:raw2} by Lemma~\ref{lem:polar}.
Equation \eqref{eq:turn} gives
$P_{M_i'} M_j=t\perp z$ and
$P_{a_j'}P_{b_j'}M_i=M_j$. The latter product equals
$P_{(a_j\vee b_j)'}$ by orthogonality of the axes.
The transition $0\to0$ satisfies \eqref{eq:raw3} directly.
Now \eqref{eq:base} gives \eqref{eq:detect} and
\eqref{eq:root}. Reading \eqref{eq:walk} backwards from
$k=9$ to $k=0$ proves \eqref{eq:laps} since the only group
update occurs in the last operation. This explains the
opposite directions of the two projection requirements
\eqref{eq:turn} and \eqref{eq:walk}.

\section{Transport from a seven-color graph}\label{sec:transport}

The number of tests, and the number of their arguments,
will matter here. In particular the existence assertion in
the last rectangle condition requires care. The neighbor
must work even if its type cannot be predicted.

A table consists of finitely many types. Some types, called
pins, occur just once. Each other type occurs once for
each label in a set $\D$ with distinguished label $\lab$.
Assign label $\lab$ to each pin. Between any two types the
table prescribes one of three rules for adjacency
\[
        \text{absent},\qquad\text{all pairs},\qquad
        \text{equal labels}.
\]
Call the last rule thin. This gives the \emph{flat} graph
for $\D$. Our reference graph is the flat graph with
$\D=\{0,\ldots,6\}$ and $\lab=0$. We call these seven labels
colors. In what follows assume this reference graph is
symmetric, irreflexive and satisfies Definition~\ref{def:rect}.

For the new graph take $\abs\D\ge7$. For each type $T$ mark
at most three slots in $\{0,\ldots,9\}$. A slot is good for
$T$ if unmarked there. For each slot $c$ and each type $T$
let $\gamma_{c,T}$ be a permutation of $\D$ fixing $\lab$
when $T$ is a pin. At slot $c$ the view of $(T,d)$ is
$(T,\gamma_{c,T}d)$. Call $c$ admissible for two vertices
if it is good for at least one. Require that for every thin
pair of types $T,U$, the truth of
\begin{equation}\label{eq:consistent}
                 \gamma_{c,T}d=\gamma_{c,U}e
\end{equation}
is independent of the admissible slot, for allowed labels
$d,e$. Use the flat rule on the views in any admissible
slot to define adjacency in the new graph.

\begin{lemma}\label{lem:transport}
The new graph is symmetric, irreflexive and satisfies the
rectangle conditions. Suppose a slot $c$ is good for all
three vertices $a,b,t$. If every representation of their
views by colors preserving and reflecting equality of labels
and equality to $\lab$ satisfies $\proj(a,b;t)$ in the
reference graph, then $\proj(a,b;t)$ holds in the new graph.
\end{lemma}
\begin{proof}
At a fixed slot any list of at most six vertices can have
its viewed labels represented by colors, with $0$ representing
$\lab$. More explicitly, choose an injection
$\eta:\{0,\ldots,6\}\to\D$ with $\eta(0)=\lab$ whose range
includes all the listed viewed labels. This is possible
by adding unused labels as necessary. The map
\[
       (T,r)\longmapsto (T,\gamma_{c,T}^{-1}\eta(r))
\]
embeds the set of reference vertices as a set containing
the listed vertices. It preserves and reflects equality.
For each pair for which $c$ is admissible it preserves and
reflects adjacency by \eqref{eq:consistent} and the definition
of the three rules.

For a list of at most six vertices, counting multiplicity,
there are at most eighteen marks in total. Some slot has
at most one mark, so is admissible for every pair of
distinct positions. Thus symmetry, the second rectangle
condition (six positions) and uniqueness in the third
(five positions) transfer. For the latter, if $c$ had two
distinct mates $t,u$ in the common neighborhood of $a,b$,
then $c\ne t$ and one could use the rectangle $(a,b;c,t)$.
Hence $a,b,c,t,u$ suffice. For irreflexivity use a slot good
for the given vertex.

For existence of a neighbor of $a$, choose a slot good for
$a$, then use the displayed map to bring back a neighbor
from the reference graph. For a rectangle on an adjacent
pair $a,b$, use a slot good for both and bring back two
distinct common neighbors. For a given rectangle $(a,b;c_1,d)$,
choose a slot good for $a,b,c_1$, possible since at most nine
slots are marked by these three. Represent all four vertices.
Every required adjacency of the rectangle is preserved
regardless of the marks on $d$. The neighbor obtained from
the reference graph is required to be adjacent to $a,b,c_1$.
All three tests are admissible irrespective of that new
vertex's marks.

Finally for $\proj(a,b;t)$ keep the stipulated slot.
The two common neighbors witnessing a rectangle can be
brought back since $a,b$ are good there. To check inclusion
of neighborhoods, include an arbitrary common neighbor
as a fourth vertex in the list. All its tests against
$a,b,t$ are admissible. The injection may be chosen anew
for each fourth vertex, since the hypothesis covers every
color representation of the triple. This proves the inclusion and
completes the proof.
\end{proof}

This argument uses both a bound on the number of positions
and a bound on how many old vertices must be adjacent to a
new witness. A slot admissible on the original list alone
would not justify the latter step.

\section{The two cycles in the graph}\label{sec:geometry}

We now describe precisely the finite data used from
Appendix~\ref{sec:table} and the changes of labels for the
two permutations. Denote the twenty directed cycle edges
by $F$. For each $f=(i,j)\in F$ add a symbol $\tau_f$,
and write $J=I\sqcup\{\tau_f:f\in F\}$. Its size is $39$.
Add a terminal edge from $i$ to $\tau_f$ for each such $f$.
The variable types are
\begin{itemize}
\item $\X,\Y$ at each position $(i,k)\in J^2$,
\item $\U,\V$ at each horizontal, respectively vertical,
move between positions using one of the forty edges,
\item two types $\Delta^0_{f,h},\Delta^1_{f,h}$ for each
$(f,h)\in F^2$.
\end{itemize}
The location of a move type is its source, and that of a
$\Delta$ is the pair of sources. In particular there are
$2\cdot39^2+2\cdot40\cdot39+2\cdot20^2=6962$ variable
types. The $329$ pins include $\A_i,\B_i$ and $\pin$.
We write $\X(i,k;d)$ for a vertex of the indicated type and
label $d$, and similarly for the other types.

\subsection{Slots and permutations of labels}

For the slot and label data of a coordinate $\tau_{(i,j)}$
use the coordinate $i$, the source of its edge. A coordinate
of $I$ has position $r$ on its cycle, with the root having
position zero. Its outgoing slot is $r$ and its incoming
slot is $r-1$ modulo ten. Use the following marks, taking
unions if slots coincide.
\[
\begin{array}{c|cc}
 \text{type}&\text{first coordinate}&\text{second coordinate}\\ \hline
 \X,\Delta &\text{outgoing}&\text{outgoing}\\
 \Y&\text{incoming}&\text{incoming}\\
 \U&\text{outgoing}&\text{incoming and outgoing}\\
 \V&\text{incoming and outgoing}&\text{outgoing}
\end{array}
\]
Pins have no marks. The two marks on the transverse
coordinate of a move allow it to participate in a square
on either side.

Use the label set $\D=\Sym(\Omega)\times\{0,\ldots,6\}$
with $\lab=(1,0)$, writing $\bar g=(g,0)$.
The extra coordinate ensures at least seven labels even for
a trivial permutation group. At slot $c$ let the symbol for
coordinate $i$ be
\[
  \chi_c(i)=
   \begin{cases}
    b+1&\text{at a nonroot position }1\le r\le c
                       \text{ on cycle }b,\\
    0&\text{otherwise}.
   \end{cases}
\]
If $T$ is located at $(i,k)$ set
$(u_c(T),v_c(T))=(\chi_c(i),\chi_c(k))$.
For pins use $(0,0)$. With $S_0=1,S_1=s_0,S_2=s_1$ put
\begin{equation}\label{eq:view}
     \gamma_{c,T}(g,r)=
        (S_{u_c(T)}\,g\,S_{v_c(T)}^{-1},r).
\end{equation}
This is a permutation, and for pins it is the identity.
At $c=0$ all symbols are zero. For $c>0$ the symbol changes
on leaving the root and changes back just after position $c$.
A suitable slot can therefore implement the update at the root
without another update along a given noninitial edge.
Different edges may use different slots. Consistency on
overlaps is what makes this prescription a single graph.

\begin{lemma}[Computer-assisted finite calculation]\label{lem:finite}
The table in Appendix~\ref{sec:table} has the following
properties.
\begin{enumerate}
\item Its seven-color graph is symmetric, irreflexive and
satisfies the rectangle conditions.
\item On each thin pair of types one of the following holds.
A type is pinned and the other has $u_c=v_c$ at every slot,
or the two ordered pairs of symbols
\[
  (u_c(T),u_c(U)),\qquad (v_c(T),v_c(U))
\]
are each constant on admissible slots after identifying
all pairs of the form $(i,i)$.
\item In the reference graph use
$\mm_i=\X(i,i;0)$, $h_i(r)=\Y(i,0;r)$,
$v_i(r)=\Y(0,i;r)$ and $y_r=\Y(0,0;r)$.
Then \eqref{eq:axis} holds. In \eqref{eq:base} the test
for $y_r\sim\mm_0$ is $r=0$. For $f=(i,j)\in F$,
\eqref{eq:turn} holds with
$t=\Delta^0_{f,f}(0)$ and $q=\X(i,j;0)$.
For every color $r$ one has
\begin{equation}\label{eq:flatwalk}
   \proj(\A_i,h_j(r);h_i(r)),\qquad
   \proj(\B_i,v_j(r);v_i(r)).
\end{equation}
The edges from axes in \eqref{eq:axis}, \eqref{eq:base}
use the all-pairs rule, the pair $\mm_i,\pin$ is absent,
and the pairs $y_r,\mm_0$ and $\pin,\Delta^0_{f,f}(0)$
use the thin rule.
\end{enumerate}
\end{lemma}

\begin{proof}
We detail the finite checks so they can be reproduced
independently of the compressed representation.
The construction in the appendix gives the following counts.
\[
\begin{array}{lr}
\toprule
 \text{unordered type pairs with all pairs present}&14\,400\\
 \text{unordered thin type pairs}&25\,079\\
 \text{vertices in the reference graph}&49\,063\\
 \text{edges}&395\,189\\
 \text{unordered distinct pairs with at least two common neighbors}
     &969\,841\\
 \text{distinct common-neighbor sets of those pairs}&312\,546\\
\bottomrule
\end{array}
\]
For a set $D$ of vertices let $B_2(D)$ consist of vertices
adjacent to at least two distinct members of $D$. It can be
computed with two initially empty sets $U,V$. For each $x$
in $D$, update $V$ to $V\cup(U\cap N(x))$ and then $U$ to
$U\cup N(x)$. After any initial segment, $U$ records at least one
incidence and $V$ records at least two. Indeed each new
incidence contributes to the second set exactly when the
vertex was already in the first. The result is $V$.

For each $a$ check $N(a)\ne\varnothing$, $a\notin N(a)$,
reciprocity of each edge and $N(a)\subseteq B_2(N(a))$.
For each $b\in B_2(N(a))$ with $b<a$ in any fixed enumeration
put $D=N(a)\cap N(b)$. Check
\begin{equation}\label{eq:bit}
  \abs{D\cap N(c)}=1\quad(c\in D),\qquad
                 B_2(D)\subseteq \bigcap_{c\in D} N(c).
\end{equation}
These are exactly the uniqueness and existence of the neighbor,
and the second rectangle condition. The converse inclusion in
the second check is automatic since $\abs D\ge2$.
To see coverage, reciprocity makes $b\in B_2(N(a))$
equivalent to $\abs{N(a)\cap N(b)}\ge2$. Thus the larger
endpoint visits each eligible unordered pair once. Every
rectangle on it is obtained by choosing two distinct members
of $D$. A point adjacent to some such two is precisely a
member of $B_2(D)$. Requiring it to see all of $D$ proves
the second condition for every choice at once. The first
test in \eqref{eq:bit} gives the unique mate of each possible
third vertex. Both tests depend only on $D$, so the full
enumeration can discard repeats of an already checked set.

For the second assertion of the lemma run through the ten
slots on each thin type pair. For the third assertion use
the indicated entries and for each $\proj(a,b;t)$ check
\[
  a\ne b,\quad t\in N(a),\quad
       \abs{N(a)\cap N(b)}\ge2,\quad
       (N(a)\cap N(b))\setminus N(t)=\varnothing .
\]
There are $20(3+2\cdot7)=340$ such projection tests.
All checks succeed. The source \texttt{make\_table.py}
builds the adjacency sets directly and implements these
loops. The supplementary Lean files check the finite data
and prove that the checks imply the required predicates.
Section~\ref{sec:verification} describes the division of work.
\end{proof}

\subsection{Returning to arbitrary labels}

On a thin pair of types the second assertion of
Lemma~\ref{lem:finite} implies \eqref{eq:consistent}.
In the pin case the other view acts on the first component
by conjugation, so it fixes $\lab$. In the other case,
equality of views of $(g,r),(h,t)$ requires $r=t$ and
\[
 h=(S_{u_c(U)}^{-1}S_{u_c(T)})\,g\,
                   (S_{v_c(U)}^{-1}S_{v_c(T)})^{-1}.
\]
An equal pair of symbols contributes the identity. Hence the
condition is independent of the admissible slot even when the
two permutations are unrelated. Lemma~\ref{lem:transport}
now supplies all rectangle conditions.

\begin{proof}[Proof of Proposition~\ref{prop:frame}]
Use the graph with these views. Set
\[
  \mm_i=\X(i,i;\lab),\qquad
  h_i(g)=\Y(i,0;\bar g),\qquad
  v_i(g)=\Y(0,i;\bar g).
\]
At every slot the label of $\mm_i$ remains $\lab$, and the
label of $\Y(0,0;\bar g)$ remains $\bar g$. Thus the table
gives \eqref{eq:axis} and \eqref{eq:base}.

For the cycle edge in position $k$ choose slot $c=8$ when
$k\le6$ and $c=3$ otherwise. This slot avoids all marks of
the types at issue. Indeed the possible marks for the
diagonal and intermediate types are $k,k+1$ modulo ten,
and for the moving $\Y$ types they are $k-1,k,9$ modulo ten.
Set $t=\Delta^0_{f,f}(\lab)$ for $f=(i,j)$, and take $q$
of type $\X(i,j)$ with the unique label viewed as $\lab$
in this slot. The views of $\mm_i,\mm_j,t$ also have label
$\lab$. Thus \eqref{eq:turn} follows from the reference
tests and Lemma~\ref{lem:transport}.

At this slot, if $k=0$ the symbols for $i,j$ are $0,b+1$.
If $1\le k\le6$ they are both $b+1$, and if $7\le k\le9$
both are zero. Consequently $h_j(g),h_i(\sigma g)$ have
the same viewed label, as do $v_j(g),v_i(g\sigma^{-1})$.
Equation \eqref{eq:flatwalk} for every color and
Lemma~\ref{lem:transport} imply \eqref{eq:walk}. Applying
Lemma~\ref{lem:polar} as explained after that lemma gives
the required OML. If $\Omega$ is finite the vertex set
and therefore the set of closed subsets are finite.
\end{proof}

\section{Extraction of a finite quotient}\label{sec:finish}

\begin{proof}[Proof of Theorem~\ref{thm:main}]
For \eqref{eq:main}, the forward validity argument is
\eqref{eq:forward}. If $w\notin W_R$, take left multiplication
on $G_R$ to obtain a permutation assignment satisfying the
relations and separating $w$ from $1$. The construction
following Proposition~\ref{prop:frame} gives a counterexample.
The same argument with a finite quotient shows that
$w\notin W_R^{\fin}$ yields a finite counterexample.

Conversely suppose \eqref{eq:identity} fails at some assignment
in a finite OML $K$. Fix all the terms at this assignment,
including $d,Y,X_0$ and both actions. On words without the
end marker put
\[
        R^+=R\cup\{(u,v): L_u^d=L_v^d
                                    \text{ as maps on }K\}.
\]
Use $R^+$ only for the rewriting argument. We do not evaluate
new lattice terms or recompute $d$.
For every word $v$, the copy tiles give $Y\le T^d_{v,v}Y$
by monotonicity and commutation. If $L_u^d=L_v^d$ then
$T^d_{u,v}=T^d_{v,v}$ and $T^d_{v,u}=T^d_{u,u}$.
The old $Y$ therefore satisfies the lower bounds for all
new tiles too. The upper bounds depend only on the letters
and still hold. Lemmas~\ref{lem:bridge} and~\ref{lem:order}
use only finitely many steps for any given path, so they apply
to this possibly infinite relation. It follows from failure
that $w\not\equiv_{R^+}\eps$.

The quotient $\dom^*/{\equiv_{R^+}}$ is a group because the
inverse relations remain. There is a well-defined surjection
\[
 \{L_u^d:u\in\dom^*\}\longrightarrow\dom^*/{\equiv_{R^+}},
 \qquad L_u^d\longmapsto [u]_{R^+},
\]
since all words with the same map are now equivalent.
Its domain has at most $\abs K^{\abs K}$ members. The natural map
from $G_R$ onto this group separates $w$. This proves
\eqref{eq:fin}. The variable and string bounds were proved
in Sections~\ref{sec:terms} and~\ref{sec:binary}.
\end{proof}

The original relations need not hold as equalities of
transformations on $K$. Adding all equalities that do hold
as transformations, and only then taking the quotient by
the enlarged list of relations, avoids any such assumption.

\section{A direct proof of inseparability}\label{sec:diagonal}

Theorem~\ref{thm:sep} asks for two implications with different
targets. On acceptance by a suitable auxiliary program we want
a word trivial in a presented group. On rejection we want an
actual finite permutation representation detecting the word.
This is related to the command simulations of
\cite{KMS} and the use of a clock in \cite{GB}.
Here we give the details for strings on stacks. The use of
left and right multiplication on strings will let us avoid
an appeal to a universality theorem for a particular counter
machine or a particular group.

\subsection{Prefix commands}

Take finite sets $Q,I,A$ of states, stack indices and symbols.
A store $u$ lies in $(A^*)^I$, with the top at the left of
each string. Products of stores are coordinatewise concatenations.
A finite list of commands has the form
\[
                 (q,u)\longrightarrow (r,v).
\]
Each such command gives every step
$(q,uz)\to(r,vz)$ with an arbitrary common tail store $z$.
Require determinism on \emph{all} configurations and distinct
terminal states $a,b$ for acceptance and rejection, respectively.
Assume a clock stack gains one symbol at each step, and each
stack loses at most one symbol. We explain below how to
implement the programs needed here with these restrictions.

If a computation ends at a particular $(b,w)$, let $C(q,u)$
be the indicator that $(q,u)$ reaches $(b,w)$, allowing zero
steps. For every command,
\begin{equation}\label{eq:indicator}
                C(q,uz)=C(r,vz)\qquad\text{for every }z .
\end{equation}
Indeed, the source of a step is not terminal and its only
successor is the indicated one. Moreover $C(a,z)=0$ for
every $z$. For each stack, its length plus the clock length
cannot decrease. Writing $c$ for the clock, we may therefore take
$B=\max_{i\in I}(\abs{w_i}+\abs{w_c})$. Indeed a predecessor
store $u$ satisfies $\abs{u_i}+\abs{u_c}\le\abs{w_i}+\abs{w_c}$.
Thus every
coordinate of every store in the support of $C$ has length
at most $B$. This proof applies even to stores that would
never be used as inputs.

\subsection{A finite presentation for the commands}

For a tagged symbol $j=(i,d)\in J=I\times A$ also write $j$
for the store with $d$ on stack $i$ and empty strings
elsewhere. Put $x^g=g^{-1}xg$ and $[x,g]=x^{-1}x^g$.
Use generators $x_q$ for $q\in Q$, a generator $h$, and
$g_j,t_j$ for $j\in J$. Set $a_q=[x_q,h]$. Impose
\begin{align*}
 [g_j,g_k]&=1 &&\text{if the stack indices differ},\\
 [g_j,t_k]&=[g_j,h]=1, & x_q^{t_j}&=x_q^{g_j},\\
 [a_q,t_j]&=[a_q,h]=[a_q,x_r]=1 .
\end{align*}
Unrestricted indices range over all their possible values.

\begin{lemma}\label{lem:shuffle}
The subgroup generated by all conjugates $a_q^u$ with
$u\in\langle g_j:j\in J\rangle$ is abelian. On it the
operations $\Delta_j(y)=[y,g_j]$ commute for different
stack indices.
\end{lemma}
\begin{proof}
The two conjugations of $x_q$ by $t_j$ and $g_j$ agree
also for their inverses, by conjugating the equality by
$g_j^{-1}t_j^{-1}$. A conjugate $x_q^u$ by a signed
$g$-word therefore equals the conjugate by the reversed
word of corresponding signed $t$'s. Indeed, replace the
first conjugation and move that $t$ past the remaining
$g$'s, then repeat. Thus $x_q^u$ centralizes $a_r$.
Conjugating both factors by $v^{-1}$ shows that $x_q^u$
centralizes $a_r^v$ for any two $g$-words $u,v$, since
$x_q^{uv^{-1}}$ centralizes $a_r$. As $h$ also centralizes
$a_r^v$, the same holds for $(x_q^u)^h$. Their quotient
$a_q^u$ centralizes $a_r^v$. The subgroup in the statement
is invariant under each $g_j$. In additive notation
$\Delta_j$ is conjugation by $g_j$ minus the identity,
which proves the commutation claim.
\end{proof}

For a store $u$ write $W(q,u)$ for the result of starting
with $a_q$ and applying $\Delta_j$ as the symbols of the
stacks are read in order from top to bottom. Choose any
interleaving preserving each of these orders. The answer
is independent of the choice by Lemma~\ref{lem:shuffle}.
Indeed the required first symbol in one reading can be
brought to the front of the other past symbols on different
stacks, after which induction applies. Complete the
presentation with
\[
                   a_a=1,\qquad W(q,u)=W(r,v)
                    \quad\text{for each command}.
\]
For this finite list choose a fixed stack order to spell
the words. Using signed letters with the usual cancellations
puts the list in the form required by Theorem~\ref{thm:main}.

\begin{lemma}\label{lem:detect}
If $(q,u)$ reaches acceptance, $W(q,u)=1$ in the group.
If it reaches rejection, some homomorphism to a finite
permutation group takes $W(q,u)$ to a nonidentity element.
\end{lemma}
\begin{proof}
Apply the symbols of a common tail to each command equality.
This proves invariance along paths. Every word at the accepting
state is trivial, proving the first assertion.

For the second, use $C$ and $B$ from \eqref{eq:indicator}.
Let $S$ be the finite set of stores satisfying the bound $B$.
On $P=(S\cup\{*\})\times S$ use the partial maps
\[
 G_j(p,s)=(p,js),\qquad T_j(p,s)=(pj,s)\ (p\ne *),
       \qquad H(*,s)=(\eps,s).
\]
Here $\eps$ is the empty store. All unlisted moves and moves
exceeding the bound are undefined. On the vector space
$\mathbb F_2^P$, let $D_F$ be pullback by a partial map $F$,
returning zero at an undefined argument. Each of the displayed
moves has bounded iteration length, hence $D_F$ is nilpotent. More explicitly
$D_{G_j}^{B+1}=D_{T_j}^{B+1}=D_H^2=0$, so the inverses
below exist by finite geometric summation.
Represent $g_j,t_j,h$ by $(1+D_F)^{-1}$ for $F=G_j,T_j,H$,
respectively. For translation $\tau_y$ by $y$ we have
\[
 \tau_y^{(1+D_F)^{-1}}=\tau_{y+D_Fy},
       \qquad [\tau_y,(1+D_F)^{-1}]=\tau_{D_Fy}.
\]
These are permutations of one finite set.

Represent $x_q$ by translation by the function $Y_q$ with
$Y_q(p,s)=C(q,ps)$ on ordinary prefixes and $Y_q(*,s)=0$.
Let $Z_{q,u}$ vanish on ordinary prefixes and have
$Z_{q,u}(*,s)=C(q,us)$. Then
\[
 D_HY_q=Z_{q,\eps},\qquad D_{G_j}Y_q=D_{T_j}Y_q,\qquad
 D_{G_j}Z_{q,u}=Z_{q,uj}.
\]
For the middle equality the common value at an ordinary
prefix is $C(q,pjs)$. If either required move overflows,
the corresponding coordinate of $pjs$ also overflows,
so this value is zero. The last equality uses the same
argument for $ujs$.

The $G$-moves on distinct stacks commute, including domains,
since the final bound implies each intermediate bound. They
commute with all $T$-moves and with $H$, by the separate
coordinates. This gives the first commutations among the
linear maps. The middle equality gives the two conjugations
of $x_q$. Now $a_q$ translates by $Z_{q,\eps}$, which has
zero pullback by every $T_j$ and by $H$. Translations commute
with one another. This verifies all remaining relations
preceding Lemma~\ref{lem:shuffle}. By induction $W(q,u)$
translates by $Z_{q,u}$. The command equalities and $a_a=1$
follow from \eqref{eq:indicator} and $C(a,s)=0$. At the
initial configuration of the rejecting computation the
translation vector takes value one at $(*,\eps)$.
\end{proof}

\subsection{Building and reading the test equation}

First fix some conventions for finite programs. A machine with
finitely many stacks may inspect all their heads at once, seeing
a separate symbol for an empty stack. In one step it replaces each
present head by a finite string and may put such a string on an
empty stack. For a fixed deterministic program each state and
tuple of heads determines at most one such simultaneous
replacement and next state. There are only finitely many
state and head tuples, so the instruction table is finite.
To compile these steps to prefix commands, put a bottom on
each stack.
Replace a bottom by the requested string followed by a bottom,
and replace an ordinary symbol by the requested string alone.
Read one symbol on each of these stacks and none on a separate
clock stack, on which one symbol is pushed. This implements the
required step on encoded stacks. Two commands enabled at the
same configuration must read the same tuple and have identical
tails. Even a malformed bottom or clock cannot introduce
nondeterminism.

We will use string registers, initially empty except for an
input register. One instruction may simultaneously assign new
register contents by concatenating up to four blocks for each
output. A block consists of a literal string determined by the
current state and heads, followed optionally by the tail of
a designated old register. This permits copying an entire
register by putting its head back. Shorter expressions are
padded with empty blocks.

Here is an explicit implementation. Use one data stack per
register and one temporary stack for each pair of block
position and destination register. Remember the old heads
in finite control and remove them. Drain all data stacks
in parallel. At each step send a copy of every symbol removed
to each temporary stack requesting that source. Thus the
temporary stacks hold reversed tails and the data stacks
are empty. Process the four positions from last to first.
For each position drain its temporary stacks onto their
destinations, then prepend the indicated literals. An
untouched stack is retained by replacing its head with
itself, or leaving it empty. Each draining loop terminates
since the maximum of the lengths being drained decreases
until it is zero. The data stacks now hold the simultaneous
assignment and all temporaries are empty. The control need
only retain the instruction, the original heads and the
stage. In particular no bound on a register length enters
the construction.

More precisely, suppose the requested blocks are $s_k t_k$,
where $s_k$ is literal and $t_k$ is a selected old tail or
empty. At the start of stage $k$ the destination contains
$s_{k+1}t_{k+1}\cdots s_4t_4$ and its $k$th temporary
holds the reversal of $t_k$. Each pop from that temporary
prepends one symbol, leaving $t_k$ in its original order
when the temporary is exhausted. Prepending $s_k$ proves the
invariant for $k-1$. The copies made before these stages
also cover repeated sources and self-assignments.

\begin{proof}[Proof of Theorem~\ref{thm:sep}]
Fix a proposed machine $D$ reading the ordinary prefix tokens
of a pair of terms. It suffices to use finite control, one-way
input and two work stacks. To see this directly, read the
input onto one stack and reverse it onto the other. A Turing
tape is now represented by the stack of symbols strictly to
the left of the head in reverse order and the stack from the
current cell rightward, with missing symbols interpreted as
blanks. To write and move right, push the written symbol on
the left stack and remove the old current cell on the right.
For a left move let $c$ be the old left head, or a blank if
absent. If $a$ is the written symbol and $t$ the old right
tail, set the right stack to $c\,a\,t$ and pop the left stack
if nonempty. A stationary move only writes. These are allowed
stack instructions. A two-stack run of $D$ can in turn be
implemented by register instructions, keeping its input in
a register. Use disjoint symbols for the work alphabet. The two work
stacks belong to the simulation of $D$. The auxiliary program
can use any fixed finite number of stacks, since the command
presentation works for every finite $I$.

Let $\Sigma$ be the finite token alphabet. Add one delimiter
to form $E$, then a distinct bottom to form $\widehat E$.
We first construct an auxiliary program \emph{without} knowing
any of the following parameters, all strings over $\Sigma$,
\[
             u,\ v,\ P_0,\ N_0,\qquad
                  G_d,\ J_d\quad(d\in\widehat E).
\]
They will be supplied as the contents of an input string $w$
over $E$, by listing the fields in a fixed order with a
delimiter after every field, including the last. A field may
be empty. The program acts as follows.
\begin{enumerate}
\item Copy the entire input $w$ into a separate register.
Read the original, storing the fields in their individual
registers. A token is appended to the current field. A
delimiter advances to the next field.
\item Start with $(P,N)=(P_0,N_0)$. Read the saved copy,
\emph{including every delimiter}, then process the bottom
once. For each such $d$ simultaneously replace
\begin{equation}\label{eq:fold}
          (P,N)\ \longleftarrow\
          (N J_d P G_d,\ J_d N G_d P).
\end{equation}
\item Run $D$ on $uPv$. Go to $a$ if $D$ answers false
and to $b$ if $D$ answers true.
\end{enumerate}
There are finitely many fields fixed by $\Sigma$. The
two assignments in \eqref{eq:fold} use exactly four blocks.
The bottom step can be triggered by observing that the saved
copy is empty. This is a finite program of the specified kind,
with arbitrary deterministic behavior, possibly stuck, on
ill-formatted field lists. Compile it and form its presentation.

We now choose the parameters. For this presentation write the
map of Theorem~\ref{thm:main} as $z\mapsto u f(z)v$. This
supplies $u,v$. Spell the group word for the initial
configuration by reading the data stack carrying $w$ \emph{last}.
All other stacks have fixed contents initially, including
the bottoms where appropriate and the empty clock. Thus
before this final stack is read there is a fixed signed
group word $z_0$. Take $P_0=f(z_0)$ and $N_0=f(z_0^{-1})$,
where inverses of words are spelled by reversing the order
and switching all signs. For the symbol $d$ on the final
stack let $G_d=f(g_j)$ and $J_d=f(g_j^{-1})$, with $j$
the corresponding tagged symbol. In particular these choices
also prescribe the fields for the delimiter and the bottom.
Now form the actual $w$ from these fields. The order of construction is
\[
 (D,\Sigma)\longmapsto\text{register program}
 \longmapsto\text{commands}\longmapsto R
 \longmapsto (u,v,f,z_0)\longmapsto w .
\]
The $4+2\abs{\widehat E}$ fields have fixed roles before
their values or lengths are known. Even the tags on the last
stack are already fixed. The only use of $w$ in the initial
configuration is as data on that stack.

If $P,N$ spell the images of a word $z$ and its formal
inverse, the first expression in \eqref{eq:fold} spells
$f(z^{-1}g_j^{-1}zg_j)$, and the second spells the image
of its inverse $g_j^{-1}z^{-1}g_jz$. Both expressions
use the old $P,N$. In particular no rule for inverting token
strings is assumed. This is an equality of strings before any
group cancellations. Hence the input to $D$ is exactly the
encoding of the identity for the initial configuration word
of this program on this $w$. It is a well-formed pair, so
$D$ must halt on it. An answer of false makes the program
reach $a$. Lemma~\ref{lem:detect} and \eqref{eq:main} then
give validity in every OML. An answer of true makes it
reach $b$. The finite permutation witness of
Lemma~\ref{lem:detect} gives a finite counterexample of
height exactly four by the construction following
Proposition~\ref{prop:frame}.
Thus a negative answer requires a positive answer on this
same pair, and a positive answer requires a negative one.
Totality on well-formed pairs excludes the only remaining
possibility, divergence.
\end{proof}

\section{Consequences and an example}\label{sec:gap}

\subsection{Keeping the presentation fixed}
In the proof just given the presentation varies with the machine.
Classical results give a different uniformity statement.

\begin{corollary}\label{cor:negative}
The free word problem for OMLs is undecidable. Validity in
finite OMLs is also undecidable. For each problem one can
fix the presentation in Theorem~\ref{thm:main} and vary only $w$.
\end{corollary}

\begin{proof}
The Novikov--Boone theorem supplies a finitely presented group
with undecidable word problem \cite{Boone,Sapir}. Apply
\eqref{eq:main}. The fixed-presentation consequence of
Slobodskoi's theorem \cite{Slob} given by Bridson and Wilton
\cite[Theorem~2.1]{BW} supplies a finitely presented group for
which $W_R^{\fin}$ is undecidable. Apply \eqref{eq:fin}.
Using signed generators or freely reducing the input makes
no difference since both transformations are effective.
These fixed-presentation conclusions are separate applications.
\end{proof}

\subsection{Finite validity without unrestricted validity}
Use the Baumslag--Solitar relation \cite{BS}. In order, take
letters $a,A,b,B$ and rules
\[
  aA=\eps,\quad Aa=\eps,\quad bB=\eps,\quad Bb=\eps,\quad
                             baa=aaab .
\]
Take $w=baBabABA$, that is $d a d^{-1}a^{-1}$ where
$d=bab^{-1}$. In this section $d$ denotes a group element.

\begin{proposition}\label{prop:gap}
For this input \eqref{eq:identity} holds in every finite OML
and fails in a height-four OML.
\end{proposition}
\begin{proof}
In a finite quotient the elements $a^2,a^3$ are conjugate.
If $a$ has order $n$, equality of their orders gives
$\gcd(n,2)=\gcd(n,3)=1$. Thus $n$ is odd. Write $2k\equiv1$
modulo $n$. Then
$d=(d^2)^k=(a^3)^k$ commutes with $a$.

For an action where the commutator survives, work on
$\ZZ\times\NN$ with $0\in\NN$. Put
\[
 \begin{aligned}
 a(x,t)&=(x+1,t),\\
 b(2q+r,t)&=\bigl(3q+((2t+r)\bmod 3),\
                                \lfloor(2t+r)/3\rfloor\bigr),
                                      \quad 0\le r<2.
 \end{aligned}
\]
Both maps are bijections. For the second recover $q$ and
$2t+r$ by Euclidean division of the first output by three
and use of the second output. Increasing $q$ by one shows
$ba^2=a^3b$. Direct substitution gives
$da(0,0)=(3,0)$ and $ad(0,0)=(2,0)$.
Apply Theorem~\ref{thm:main} and its height-four construction.
\end{proof}

In particular the finite OMLs do not generate the variety
$\ol$. The free OML on sixty generators is not residually
finite, as the two different values of this pair of terms
agree under every homomorphism into a finite OML.
The formulas specify an ordinary identity without a need
to print its fully expanded tree. With the precise folding
convention of Section~\ref{sec:terms}, the accompanying
compiler gives $273\,615$ distinct subterms and
$1\,466\,385\,743\,144$ prefix tokens including equality.
Repeated transition clauses are retained in these counts.

\subsection{The number of variables}

\begin{corollary}\label{cor:three}
Three is the least number of variables for undecidability of
$\Eq(\ol)$. The free OML on three generators is not residually
finite.
\end{corollary}
\begin{proof}
Harding's embedding of the countably generated free OML in
the three-generated free OML \cite[Theorems~6.3 and~6.4]{Hard}
gives sixty fixed ternary terms representing free generators.
Substituting them preserves and reflects equality in the
free algebra. This gives the first negative assertion. An
embedding also carries the pair in Proposition~\ref{prop:gap}
to distinct elements that no map to a finite OML separates.
The free algebra on two generators is finite
\cite[Theorem~12]{HW}, so a table suffices in two variables.
\end{proof}

The embedding preserves $0,1$, meet, join and orthocomplement.
For any pair $s,t$ in sixty variables and its substitution
$s^*,t^*$ we have $s=t$ in the free algebra if and only if
$s^*=t^*$ there in rank three. The fixed finite list of terms
can be built into a machine. A finite assignment distinguishing
$s^*,t^*$ would restrict to one distinguishing $s,t$, but the
extension of a given finite assignment along the embedding does
not follow. We make no three-variable assertion about finite
validity, preservation of counterexample height or simple lattices.

\appendix
\section{Specification of the finite table}\label{sec:table}

Here are full construction rules for Lemma~\ref{lem:finite}.
They use only the flat seven-color graph. The ten slots do
not enter the edge construction. The axes and squares build
on the projection graph of \cite[Section~3]{PH}. The new
requirements in \eqref{eq:turn} couple both coordinates to
the anchor. The extra terminal edges provide a second endpoint
with the same axis pair up to the simultaneous exchange of
the two axis partners. The diagonal vertices and extra pins
then supply the prescribed common neighbors. We give all the
instructions since a missing incidence can affect the
orthomodular law.

For two lists of disjoint pairs, the instruction
$\sh{L}{R}$ inserts the edge in each indicated pair and all
edges from vertices of $L$ to vertices of $R$. There are no
additional edges from this instruction. Concatenations of
lists within a side are denoted by commas. For instance
$\sh{(x,y)}{(z,w)}$ inserts all six edges on its four
vertices. Repeated edges throughout are taken just once.

\subsection{Axes, points and squares}

Start with pins $\A_i,\altA_i,\B_i,\altB_i$ for $i\in I$.
Use the convention, for $f=(i,j)\in F$,
\[
 \A_{\tau_f}=\altA_j,\quad \altA_{\tau_f}=\A_j,\qquad
 \B_{\tau_f}=\altB_j,\quad \altB_{\tau_f}=\B_j .
\]
The slot data for $\tau_f$ use $i$.
Insert
\[
  \sh{(\altA_i,\A_i)_{i\in I}}
     {(\altB_i,\B_i)_{i\in I}}.
\]
A point is $p=(i,j;r)$ with $i,j\in J$ and $0\le r\le6$.
Use $\X_p,\Y_p$ for its two vertices. Write $p\to_H q$
when the first coordinate takes an edge and $p\to_V q$ when
the second does, keeping all remaining data the same.
Use vertices $\U_{pq}$ and $\V_{pq}$ respectively. Here both
cycle and terminal edges are allowed. For an axis pin $x$
of the first kind and $y$ of the second put
\[
  C(x,y)=\big((x,y),\;
   (\X_p,\Y_p)_{p=(i,j;r),\ \altA_i=x,\ \altB_j=y}\big).
\]
For $i,j\in I$ insert
\[
  \sh{C(\altA_i,\altB_j)}{C(\A_i,\B_j)},\qquad
  \sh{C(\altA_i,\B_j)}{C(\A_i,\altB_j)}.
\]
For every point $p=(i,j;r)$ insert
\begin{align*}
 &\sh{(\A_i,\X_p),\;(\X_s,\U_{sp})_{s\to_H p}}
     {(\B_j,\Y_p),\;(\Y_t,\V_{pt})_{p\to_V t}},\\
 &\sh{(\B_j,\X_p),\;(\X_s,\V_{sp})_{s\to_V p}}
     {(\A_i,\Y_p),\;(\Y_t,\U_{pt})_{p\to_H t}}.
\end{align*}
For each $p\to_H q$ and each $p\to_V t$ insert, respectively,
\[
   \sh{(\X_p,\Y_q)}{(\B_j,\U_{pq})},\qquad
   \sh{(\X_p,\Y_t)}{(\A_i,\V_{pt})}.
\]
For each square $p\to_H q\to_V s$ and
$p\to_V t\to_H s$ insert all three of
\begin{align*}
 &\sh{(\X_p,\Y_s)}{(\U_{pq},\V_{qs}),(\V_{pt},\U_{ts})},\\
 &\sh{(\X_p,\V_{qs})}{(\U_{pq},\Y_s)},\qquad
  \sh{(\X_p,\U_{ts})}{(\V_{pt},\Y_s)} .
\end{align*}

\subsection{Diagonals and the anchor}

For $f=(i,j)$ and $h=(k,m)$ in $F$, let
$p=(i,k;r)$. For each $r$ and $\nu=0,1$ take a new
vertex $\Delta^\nu_{f,h}(r)$. Join it by three single
edges to $\X_p,\Y_s,\Y_t$ with
\[
\begin{array}{c|cc}
 \nu&s&t\\ \hline
 0&(j,m;r)&(\tau_f,\tau_h;r)\\
 1&(j,\tau_h;r)&(\tau_f,m;r).
\end{array}
\]
The remaining instructions are at color zero only. Use
$D_i=(i,i;0)$ for $i\in J$ and
$\delta_f=\Delta^0_{f,f}(0)$. Introduce pins
$\pin$, $c_i,e_i,z_i,z_i^+$ for $i\in I$, and
$t_f,v_f,h_f$ for $f\in F$. In lists, $f:i\to$ means
that $f$ has source $i$, and $f:\to i$ that it has target $i$.
For every $i\in I$ insert
\begin{align*}
 &\sh{(\X_{D_i},c_i),(\pin,z_i)}
     {(\delta_f,t_f)_{f:i\to},(t_f,v_f)_{f:\to i}},\\
 &\sh{(\Y_{D_i},e_i),(\pin,z_i^+)}
     {(\delta_f,h_f)_{f:\to i}} .
\end{align*}
For each $f=(i,j)$ put
\[
      p=D_i,\qquad q=(\tau_f,i;0),\qquad
      t=(i,\tau_f;0),\qquad s=D_{\tau_f}.
\]
Insert
\begin{align*}
 &\sh{(\X_p,\delta_f),(\X_{D_j},\X_s)}
     {(c_i,t_f)},\\
 &\sh{(\X_p,\Y_s),(e_j,h_f)}
     {(\Y_{D_j},\delta_f),(\U_{pq},\V_{qs}),(\V_{pt},\U_{ts})}.
\end{align*}
For use in the last instructions remember $R_f=\V_{qs}$
and $S_f=\U_{ts}$. Given a list of vertices $L$, let
$P(L)$ denote a list pairing each listed vertex with a
fresh private pin for that occurrence. For each $j\in I$
insert
\[
  \sh{P(\altA_j,e_j)}{P((R_f)_{f:\to j})},\qquad
  \sh{P(\altB_j,e_j)}{P((S_f)_{f:\to j})}.
\]
This finishes the graph. In particular there are
$2(2\cdot19+20)=116$ private pins, for a total of
$4\cdot19+1+4\cdot19+3\cdot20+116=329$ pins.

\subsection{Reading off the type table}

For each pair of types without edges set the rule to absent.
Otherwise use the all-pairs rule if both types are pins or
if any edge between them has unequal colors, counting a pin
as zero. Use the thin rule in every remaining case.
Reconstruct every row of the graph from these rules and
check equality with the original row, including all missing
edges. This succeeds. Running the same instructions with two
colors gives exactly the same type table and the same slot
data. For the Lean input the script packs rows in groups of
32. Each row records ten pairs of two-bit symbols, three
four-bit marks (ignored on pins), the number of neighbors
in the type table and a list of neighbor indices with one
flag each. The checks concern the decoded table itself,
so the packing algorithm need not be trusted.

\section{Computability and verification scope}\label{sec:verification}

The conversion of the input uses only finite lists, term
constructors and natural-number arithmetic. Choosing orbit
representatives or a regular action is needed only for the
existence of a counterexample. In particular the algorithm
producing the identity does not solve any equality problem
in the group.

\paragraph{Formal statements.}
The companion Lean 4.36.0 project uses the standard library.
The simultaneous reduction is in \texttt{Anchor.main} in
\texttt{Solution.lean}. The first part quantifies over every
finite alphabet and every list satisfying the inverse-letter
requirement. It gives the prefix form and both equivalences
simultaneously. Validity in this declaration is validity of
a string coding an actual pair of terms, with ill-formed strings
excluded. The $65$ tokens are the sixty variables, $0$,
meet, join, orthocomplement and equality. The top is written
as $0'$. Unique parsing is proved in \texttt{Prefix.lean}.
All carriers range over Lean's \texttt{Type}, and finiteness
means coverage by a list. The structures
\texttt{Orbit.BoundedJoin} and \texttt{Orbit.OML} express the
bounded lattice and orthomodular axioms directly.
For unrestricted validity it would suffice even to quantify
over countable models, by passing to the subalgebra generated
by the values of the variables of a failed equation.

The second part of \texttt{Anchor.main} is the concrete
finite-valid and unrestricted-invalid assertion of
Proposition~\ref{prop:gap}. The final part gives separately
the two implications from the respective group decision
problems to undecidability. The computational model in
\texttt{Automaton.lean} has finite control, a one-way input
and two stacks over a finite alphabet. A work step examines
and replaces the two top symbols, treating an empty stack
separately. Such a device can first copy the input onto a
stack, reverse it onto the other, and simulate a Turing tape
by storing the two sides of the head on the stacks. Conversely
these finite instructions can be simulated on a Turing tape.
The Lean argument for composition in \texttt{Machine.lean}
keeps the unused suffix of one of $u,v,f(a)$ and an end flag
in finite control. It covers empty strings among the codes.
The classical group undecidability theorems are external
inputs only to the proof of Corollary~\ref{cor:negative}
and its fixed-presentation assertions.

For the direct proof, \texttt{Direct.solution} in
\texttt{Conclusion.lean} includes the reduction, the height
assertions, the explicit separation, Theorem~\ref{thm:sep}
and the three undecidability conclusions for all OMLs, all
finite OMLs and finite OMLs of height exactly four. The declaration
\texttt{Direct.problemThree} asserts directly that there is
no Turing machine deciding equality of the given term pairs
in all OMLs. It has no group-theoretic hypothesis.
\texttt{Direct.diagonalTest} gives the single test pair and
the consequences of each halting answer. In
\texttt{Turing.lean} missing tape cells are blank on both
sides, and the simulation on two stacks is proved from the
one-tape transition rules. It suffices to simulate this
direction. The two-stack diagonalization is in
\texttt{Diagonal.lean}. A table with finite domain can be
used in full without assuming an enumeration of programs.
The conclusions for three variables use the separate
free-algebra results cited in Section~\ref{sec:gap} and lie outside the formal claim.

\paragraph{The finite certificate.}
In \texttt{BitRect.lean} natural numbers encode sets by
their bits. The proof of the counting procedure for $B_2$
and the tests in \eqref{eq:bit} are independent of the table.
The table is in \texttt{Data.lean}. There are $91$ section
modules of kernel decision proofs, assembled by
\texttt{AllRows.lean}. To limit the computation, order the
vertices by type, and within a type by color. Any permutation
of the six nonzero colors is an automorphism of the flat
graph. Keep rows for pins and for colors $0,6$ of each
variable type. For a pair with larger vertex $a$, send its
color to $6$ if nonzero. Different types retain their order. Within a single
type the larger color is nonzero. Transposing it with $6$
leaves the smaller color strictly below $6$. Thus the image
pair is examined in the retained row. The same permutation
transports $D$, all possible mates and all inclusions in
\eqref{eq:bit}. The one-vertex checks transfer by the same
argument without the order constraint. Thus $329+2\cdot6962=14\,253$
rows suffice. More explicitly, number pins from $0$ to
$328$ and the remaining vertices by $329+7t+r$ with
$0\le t<6962$, $0\le r<7$. For each row index $i$
check the implication from the guard
\[
 i<329\quad\text{or}\quad (i-329)\bmod7\in\{0,6\}
\]
to the row predicate. The $724$ consecutive half-open
intervals in the $91$ modules partition $[0,49063)$.
The separate slot checks use $114$ intervals covering
$[0,7291)$. The projection tests could also be reduced
to $20(3+2\cdot2)=140$ by fixing zero and choosing a
single representative of the nonzero colors in
\eqref{eq:flatwalk}. The full computation uses all $340$.
The proof of the row reduction is in
\texttt{OrbitCheck.lean}. The slot and projection computations
are in \texttt{Colors.lean} and \texttt{Geometry.lean}.
The passage to arbitrary label sets and then to OMLs is
proved in the project. The separate declaration
\texttt{Anchor.atFour} in \texttt{Boundary.lean} records
the stronger height assertion for counterexamples.
The full build and the declaration and axiom checks can
be replayed with the included instructions.

\paragraph{Independent arithmetic checks.}
The standard-library Python programs construct the flat
graph and check all rows without reducing by color
permutations, regenerate the packed data and decision
declarations, and produce the shared term graph for a
presentation and word. The input for
Proposition~\ref{prop:gap} is the default example in
\texttt{compile\_terms.py}. The compiler uses zero-based
letter indices. It compares the two term lengths computed
from the graph with the counts obtained from the input
lengths. The Python source, the correspondence of the
appendix instructions with the packed data and the reported
size statistics are separate from the Lean proof. The
mathematical reduction needs a table satisfying the finite
predicates, regardless of how the table is found.

\paragraph{Reproduction.}
From the ancillary directory run, with assertions enabled,
\begin{verbatim}
python3 -B python/make_table.py
python3 -B python/reproduce.py
python3 -B 05_lean/replay.py
\end{verbatim}
The first command checks all rows and the projections.
The second compares the regenerated table, slot data and
row proofs byte for byte with the sources. The third runs
the formal proof with the pinned toolchain. The symmetry
argument reduces the finite computation. It does not eliminate
the need to evaluate the remaining predicates.

\paragraph{Use of computational tools.}
OpenAI Codex assisted with mathematical reasoning, the
preparation and revision of proofs, and internal checks of
the manuscript against the formalization and computations.
The scope of the machine-checked results is specified above.

\end{document}